%% file: main.tex
\documentclass[12pt, letterpaper, onecolumn]{amsart} 
\input{preamble.tex}

\input{./style/my_tikzit.sty}
\input{./style/tikz_master.tikzstyles}

\input{./style/tikz_adjustments.sty}

\title[The double category \dqrel]{The double category of quantum functions and relations}
\author{Adina Goldberg}
\thanks{This material is based upon work supported by the Swedish Research Council under grant no. 2021-06594 while the author was in residence at Institut Mittag-Leffler in Djursholm, Sweden during the program Operator Algebras and Quantum Information in Spring 2026. Furthermore, this research was supported by the Fields Institute for Research in Mathematical Sciences. Its contents are solely the responsibility of the authors and do not necessarily represent the official views of the Institute.}
\date{\today}

\begin{document}

\begin{abstract}
\noindent
We introduce a framework for reasoning about finite quantum structures: The double category \dqrel\ of finite quantum sets, functions, and binary relations builds on the work of Weaver, Kornell, Musto, Reutter, and Verdon. It is a candidate for a $\dagger$-compact double category in the sense that there is a $\dagger$ structure on squares that is compatible with the duals structure. The 2-categories \qset\ of finite quantum sets and quantum functions, and \qrel\ of finite quantum sets and binary relations arise as the vertical and horizontal 2-categories of \dqrel\ and a subcategory \dqrel$_1$ respectively. Restricting to classical objects, morphisms, and squares recovers the double category \drel\ of finite sets, functions, and binary relations. We suggest initial applications to the theories of quantum graphs (from operator algebras) and quantum games (from quantum information theory).

\end{abstract}

\maketitle

\tableofcontents
\addtocontents{toc}{\setcounter{tocdepth}{1}}

\section{Introduction}

Quantum information theory is built on Hilbert spaces and their operators. With that said, reasoning about quantum circuits, protocols, and communication can quickly become unwieldy in that framework. Reasoning directly with operators on a Hilbert space can be seen as analogous to using a low-level programming language, in that fundamental constructions can appear quite complicated or technical.

As quantum information theory has become more sophisticated, there has been a clear need for higher-level languages. The program of categorical quantum mechanics initiated in \cite{AC04} (applied to the creation of the ZX-calculus for quantum programming -- see \cite{ZX24} for a comprehensive reference) as well as the recent development of quantum graph theory (treating quantum graphs as mathematical objects in their own right -- see for instance \cite{SN26} for a recent treatment) are both examples of programs where language is developed to address these shortcomings. 

As part of the ongoing quest for high-level descriptions of the structures underlying quantum information, we present, in Section \ref{sec:dqrel}, a double-categorical framework with a direct analogy to finite sets, functions, and relations, effectively compiling the 2-categories \qrel\ of \cite{Kor20} and \qset\ of \cite{MRV18} into a double category, \dqrel. This double categorical formulation allows for direct quantum extensions of objects given by finite sets with binary-relation preserving functions. It treats maximally quantum and fully classical systems in one framework.

The present work is heavily influenced by the ideas of Kornell on canonical quantizations of discrete structures, as powerfully motivated in \cite[Section 1.5]{disc1}. Kornell's program is presented in \cite{disc1} and applied to existing quantum discrete structures in \cite{disc2}. The program establishes a predicate quantum logic (extending the quantum logic of Weaver which extends that of Birkhoff and von Neumann), and applies to $\ell^\infty$ and not just finite direct sums of matrix algebras. It provides unified logical foundations for quantum discrete structures. 

Here, we develop an alternative, double-categorical perspective, bringing to the forefront compositionality of properties of finite quantum structures (by pasting squares). The properties presented in Section \ref{sec:app} (and likely many other properties of quantum graphs, games, and finite quantum groups) appear as squares in \dqrel, making it a natural tool in these areas of research. Our original motivation for defining \dqrel\ is as a tool to clarify and perhaps remedy foundational issues in quantum graph theory. This is an area of ongoing work by the author, and is outside the scope of the present article.

Outside of quantum information theory and quantum graph theory, \dqrel\ may be of interest in higher category theory as a new example of a monoidal double-category with candidate double dagger and duals structures. These structures are described in Sections \ref{sec:monoidal}, \ref{sec:ddagger}, \ref{sec:dduals}, and \ref{sec:compat}.

\subsection{Terminology and notation}
Quantum sets in this note are always taken to be finite. We work with two types of projections. An element of a quantum set $X$ will be called a projection if it is a self-adjoint idempotent (or in the language of quantum sets -- a real, multiplicative map from the unit quantum set $\mathbb C$). A linear map $X\to X$ will be called a projector if it is a projection as an element of the quantum set $\mathrm{End}(X)$ (a self-adjoint, idempotent map).

We use square brackets for two types of range projections, but in context it should be clear which one is meant. For a self-adjoint operator $S:X\to X$, $[S]$ denotes the projector onto its range, and for a real linear map $S:X\to Y$, $[S]$ denotes the real Schur idempotent which is the orthogonal Schur projector onto its range as a Schur multiplier. The overloaded notation is chosen because these two notions are enmeshed (see Proposition \ref{prop:rotate}).

Transposes in this work will be taken to reverse the order of the tensor product, in a departure from the previous work of the author. This makes for a cleaner graphical calculus, as it does not introduce a crossing.

\subsection{Perspectives on quantum relations}
\label{sec:perspec}

In order to relate our approach to the existing literature on quantum analogues of binary relations, it will help to understand how to split a quantum set as the tensor product of Hilbert C$^*$ modules. First, we recap our approach to quantum sets, following \cite{MRV18}.

Concretely, quantum sets are multi matrix algebras $$X := \bigoplus_{k=1}^K M_{n_k}(\bb C)$$ with a blockwise rescaled multiplication $m_X(x \otimes x') := x r_X^{-1} x' $, where $r_X$ is the invertible central element given by $r_X:= \bigoplus_{k} \sqrt{n_k}I_k$, and a correspondingly rescaled unit $1_X := r_X$. Then, the Hilbert space structure is given by the Hilbert-Schmidt inner product $\langle x, y\rangle := \mathrm{Tr}(x^*y)$.

This concrete approach comes from the fact that all $\dagger$-SSFAs (special symmetric Frobenius algebras) in \fhilb\ are of this form (see for instance \cite{catsQT}). A quantum mechanical perspective is that our quantum sets are the observable algebras of Kornell's quantum sets of \cite{Kor20}, given by tuples of Hilbert spaces, representing classical mixtures of quantum spaces. The reason for the strange normalization is that $m_X m_X^\dagger = 1$, simplifying graphical computations. This is what is meant by \emph{special} in the Frobenius algebra setting.

\begin{remark}[Splitting quantum sets]\label{rem:split}
    Let $(n_1, \dots, n_K)$ denote the quantum set with matrix blocks of the given sizes, with $N:= \sum_{k=1}^K n_k$. Also let $[K]:= (\underbrace{1, \dots, 1}_K)$ be the quantum set corresponding to the classical set $\{1, 
    \dots, K\}$. Note $[K]$ is isomorphic to the center of $X$. Then $(n_1, \dots, n_K)\cong \bb C^{N}\otimes_{[K]} (\bb C^{N})^*$ where there is a quotient by inner action of $[K]$. The action is induced blockwise on $\bb C^{N} = \bigoplus_k \bb C^{n_k}$ by the action of $(1) = \bb C$ on each block by scalar multiplication.

    For a quantum set $X = (n_1, \dots, n_K)$ as above, we will use the notation $\sqrt X$ to mean $\bb C^N$ as a right $[K]$-module with that same action coming from the structure of $X$. Similarly, we use $\trqs X$ to mean the dual (left) module. Then we have $X = \sqrt X\ \trqs{X}$ in \twofhilb. 
    
\end{remark}

\begin{remark}[Perspectives on quantum binary relations]
There are many equivalent ways of working with binary relations between quantum sets $X$ and $Y$. Most amenable to our compositional approach will be to define a quantum relation as an $X-Y$ bimodule projector $X\otimes Y \to X\otimes Y$. By considering the range of this projector, one can think of a quantum relation as an $X-Y$ bimodule in $X\otimes Y$. (An operator algebraist reader may have expected to see commutants here. We will momentarily clear up the confusion.)

Our quantum relations are essentially the quantum relations of \cite[Definition 7.2]{MRV18}, which they show to be equivalent to Weaver's quantum relations \cite{Wea10} ($X'-Y'$ bimodules in a linking algebra) in the finite dimensional setting. Indeed, if we split $X, Y$ as in Remark \ref{rem:split}, we can explicitly go back and forth between our approach and the finite dimensional version of Weaver's approach. Indeed, Weaver's quantum relations are naturally submodules $V \leq \trqs{X} \sqrt{Y}$ which can be identified with $X-Y$ bimodules $W = \sqrt X V \trqs Y$. The fact that this gives a well-defined bijective correspondence follows from extending the proof of \cite{MRV18} to rectangular quantum relations and then taking direct sums. The crucial fact here is that left multiplication by $x\in X$ is realized on $W = \sqrt X V \trqs Y \leq X \otimes Y$ by $L_x \otimes \id_Y$. Restricted to $W$, this is given by $l_x \otimes \id$ where $x \mapsto l_x \in \mathrm{End}(\sqrt X)$ via the isomorphism $X = \sqrt{X}\ \trqs{X} \cong \mathrm{End}(\sqrt X)$.

Kornell's 2-category \qrel\ is based on the quantum relations of Weaver. However, Kornell explicitly describes quantum relations in \cite[Def 3.1]{Kor20} as matrices of subspaces. These are subspaces of $\mathrm{Hom}(\sqrt{X_k},\sqrt{Y_\ell}) \cong \trqs{X_k}\sqrt{Y_\ell} $ indexed by the atoms (corresponding to simple direct summands) of $X, Y$.

We will shortly introduce our other primary approach to quantum relations, via Schur-projectors. These are studied in detail from an operator algebraic perspective in \cite{Daw26} where they are referred to as adjacency operators, building off of the quantum graphs literature. Here, we will call them incidence operators.

Some of the results in this paper reproduce parts of Verdon's work \cite{Ver24} on covariant quantum combinatorics. Our reason for allowing some duplication here is to make this document self-contained, and make some calculations more explicit. In some cases a direct proof is simpler than setting up the necessary machinery to apply Verdon's results directly. The main overlaps are in understanding composition of quantum relations in Section \ref{sec:compose}, and regarding the correspondence of Proposition \ref{prop:rotate} between incidence operators and bimodule projectors.

Verdon expands on the approach of \cite{MRV18}, working categorically in a setting that respects a group action. Letting that action be trivial, Verdon's framework is directly applicable here. The setting that we work in is the double of Verdon's setting, in that from here onwards, we don't explicitly split our quantum sets over their centers. To go back and forth between the setting of \cite{Ver24} and the approach taken here, use Remark \ref{rem:split} to split our quantum sets.
\end{remark}

\section{The double category \dqrel }
\label{sec:dqrel}
We aim to define a double category of quantum sets, functions, and relations, \dqrel.

\begin{defn}[Quantum relation]
    A quantum relation $X \relto Y$ is a projector $P: X\otimes Y \to X \otimes Y$ that is an $X$-$Y$ bimodule map.
\end{defn}

It is convenient, when working with quantum relations, to go back and forth between the bimodule projector $P$ and a corresponding incidence operator $\varphi:X \to Y$ that is being projected onto. 

\begin{defn}[Choi-Frobenius representation]
Given $t:X\to Y$ linear, define its Choi-Frobenius representation
\begin{align*}
\frob t &:X \otimes Y \to X \otimes Y \\
\frob t &:= (\id_X \otimes m_Y)(\id_X \otimes t \otimes \id_Y)(m_X^\dagger \otimes \id_Y) = \resizebox{!}{2em}{\input{choi\_frob.tikz}} 
\end{align*}    
\end{defn}

This correspondence comes from composing the left-regular representation with the Choi-Jamiołkowski isomorphism, and can be understood at the level of linear maps $X\to Y$ and $X-Y$ bimodule maps on $X\otimes Y$. Indeed, one can write $\frob t = L_{C_t}$ where $C_t \in \op X \otimes Y$ is the Choi matrix of $t$, and $L_\square$ is left-multiplication.

The reason for including Frobenius in the naming is twofold. First, $\frob X := \frob {\id_X}$ is the Frobenius composite, which can be built out of the multiplication and comultiplication of $X$ in three different ways. 
\ctikzfig{frob}
This is a key feature of quantum sets. The second reason is that `Choi representation' alone is ambiguous, and could simply be referring to the Choi matrix of the linear map.

Note that by definition, $\frob t$ is always an $X$-$Y$ bimodule map. The following result is a very slight generalization of \cite[Theorem VII.7]{MRV18}. The proof is nearly identical. It also is quite similar to \cite[Theorem 5.3]{Daw26}.

\begin{prop}\label{prop:rotate}
If $\varphi:X \to Y$ is a real Schur-idempotent linear map, then $\frob \varphi$ is a quantum relation. Conversely, if $P:X \relto Y$ is a quantum relation, there is a real Schur-idempotent linear map $\varphi:X \to Y$ such that $P= \frob{\varphi}$.
\end{prop}

In fact, in \cite[Proposition 3.5]{Ver24}, Verdon shows (in the more general covariant setting) that a mapping one can build from composing our Choi-Frobenius representation with a range projection defines a full $\dagger$-functor from the category of quantum sets with CP maps to \qrel. Once we have defined composition and dagger structure, we prove a similar result in our setting.



The above result invites the following terminology.
\begin{defn}[Incidence operator]
    A linear map $\varphi:X \to Y$ that is real and Schur-idempotent is called an \emph{incidence operator} from $X$ to $Y$.
\end{defn}
So we are free in our setting to go back and forth between bimodule projectors and incidence operators. These incidence operators are the adjacency operators of \cite{Daw26}. As the quantum sets $X, Y$ may be distinct, we introduce alternate terminology.

Concretely, given a quantum relation $P: X\relto Y$, the associated incidence operator $\varphi:X \to Y$ with $P= \frob \varphi$ is given by $$\varphi = (1_X^\dagger \otimes \id_Y) P (\id_X \otimes 1_Y) =\input{rel\_op.tikz}$$

In the $\dagger$-compact 2-category \qrel, objects are quantum sets, 1-arrows are quantum relations, and 2-arrows are containment of quantum relations. Note that the 2-arrows must be between parallel quantum relations. In other words, it only makes sense to consider a 2-arrow $P \Rightarrow Q$ if $P, Q: X \relto Y$ for some quantum sets $X, Y$.

Here, containment of quantum relations needs to be generalized, as we would also like to compare quantum relations on different quantum sets, via a pushforward along a pair of morphisms. We take a slightly different approach from Weaver's CP morphisms as defined in \cite{Wea21}. Here we restrict to only the `pure' theory of $*$-cohomomorphisms, but then extend to families of these maps, so all of our CP morphisms will be replaced by quantum functions. However, we will see in Proposition \ref{prop:1dim} that all quantum functions can be taken to be 1-dimensional, so one could work only with $*$-cohomomorphisms without loss of generality.

The terminology \textit{quantum functions} was introduced by Kornell in \cite{Kor15}. We work in the finite-dimensional framework for quantum functions introduced in \cite{MRV18} along with the category \qset\ of quantum sets and quantum functions. In finite-dimensions, this is equivalent to Kornell's framework.

We construct a double category \dqrel\ as follows. This category is a quantum analogue of the double category \drel\ of sets, functions, and relations.

\begin{defn}[\dqrel]
The double category \dqrel\ is defined as follows.
\begin{description}
    \item[Objects] Quantum sets $X,Y,A,B,Z,W\dots$
    \item[Vertical morphisms] Quantum functions $(f, \cl H), (g, 
    \cl K), (h, \cl L)\dots$
    \item[Horizontal morphisms] Quantum relations $P, Q, R \dots$
    \item[Squares] Containment of pushforwards of quantum relations by pairs of quantum functions, linked by a linear map $\ell, m\dots$ facilitating composition on the Hilbert space wire.
\end{description}
\end{defn}

We represent squares as follows:
\ctikzfig{squares}

The 2-cell $\ell$ is oriented diagonally because it witnesses a downwards implication (acting as a quantization of $P$ implies $Q$) using a map from left to right that transforms the ancillary Hilbert spaces.

Here, $\ell: \cl H \to \cl K$ is a linear map between the two Hilbert spaces of the given quantum functions. The existence of the depicted square witnesses the equation
$$(f \otimes_{\ell} g) \circ P = Q \circ (f \otimes_{\ell}g) \circ P$$
or equivalently
$$Q^{\perp} \circ (f \otimes_{\ell}g) \circ P = 0$$
where $\otimes_{\ell}$ means to not just take the Hilbert space tensor product of linear maps but to then also apply $\ell: \cl H \to \cl K$ to the $\cl H$ output of the left-hand map, and plug it into the $\cl K$ input of the right-hand map. Furthermore, composition with the projections $P$ and $Q$ implicitly ignores the $\cl H$ and $\cl K$ legs, and would be more precisely denoted by composition with $\id_{\cl H} \otimes Q$ and with $P \otimes \id_{\cl K}$. 
In pictures
\ctikzfig{square}

\begin{remark}[Why do we allow 2-cells to be arbitrary linear $\ell$?]
    One might expect to only allow the connecting maps between the left and right Hilbert spaces to be linear isomorphisms or perhaps isometries. One reason to allow all linear maps is to get a vector space of squares. There is also a deeper reason, that we will uncover momentarily by asking a related question: Is it enough to only include $1$-dimensional (classical) quantum functions? This would make \dqrel\ more clearly analogous to \drel.  It is not difficult to check that all finite-dimensional quantum functions $(f,\cl H): X \to A$ correspond to $1$-dimensional quantum functions $(\tilde f, \bb C): Z_{\cl H} \otimes X \to A$ where $Z_{\cl H}$ is $B(\cl H)$ with multiplication and unit reweighted to ensure $m m^\dagger = \id$. (Equivalently $Z_{\cl H}$ is the unique simple $\dim(\cl H)^2$-dimensional quantum set.) The correspondence $f \mapsto \tilde f$ comes from bending the output $\cl H$ wire down and multiplying by $\sqrt {\dim H}$, or in other words, the canonical linear isomorphism $\mathrm{End}(\cl H \otimes X, Y \otimes \cl H) \cong \mathrm{End}(\cl H \otimes \cl H^* \otimes X, Y)$ but scaled for the reweighted algebra structure of $Z_{\cl H}$.
    \ctikzfig{finite\_to\_1dim} 
    One can check that each of the three properties $\tilde f$ needs to satisfy to be a quantum function is satisfied iff the same property is satisfied by $f$. 

    A natural followup question is whether this correspondence extends to squares in \dqrel. We now show that it does, justifying the use of arbitrary linear maps $\ell$ by reducing all squares to $1$-dimensional squares.
\end{remark}

\begin{prop}[All squares are 1-dimensional]\label{prop:1dim}
Let $\cl H, \cl K$ be finite-dimensional Hilbert spaces. Let $Z_{\cl H}, Z_{\cl K}$ be given by $B(\cl H), B(\cl K)$ respectively rescaled to be quantum sets. Let $\tilde f, \tilde g$ be the $1$-dimensional quantum functions canonically corresponding to $f, g$. Let $\ell: \cl H \to \cl K$.  Let $$\doub(\ell) := \frac{\sqrt{\dim \cl H \dim \cl K}}{\mathrm{Tr}(\ell\ell^\dagger)} \ell \otimes \ell_*$$
for $\ell \neq 0$ and $\doub(0) := 0$.
Then $\doub(\ell):Z_{\cl H} \to Z_{\cl K}$ is an incidence operator, and we have
\input{1dim\_square.tikz}

\end{prop}

The tensor product of relations depicted at the top of the righthand square is described in Section \ref{sec:monoidal}.

\begin{proof}
    The reader may verify that $\doub(\ell)$ is a real Schur-idempotent. In fact, $\doub(\ell) = [\ell \otimes \ell_*]$ as a map $Z_{\cl H} \to Z_{\cl K}$.
    If $\ell = 0$, then both sides are vacuously 2-cells, because every subspace contains $0$. So we can assume $\ell \neq 0$. 
    The lefthand square is equivalent to $Q^{\perp}(f\otimes_{\ell} g)P = 0$, which holds iff  $(Q^{\perp}(f\otimes_{\ell} g)P)\otimes \ell_* = 0$, because $\ell \neq 0$. Now, multiply both sides by $\sqrt{\dim \cl H \dim \cl K}\ \mathrm{Tr}(\ell \ell^\dagger)^{-1}$ and then bend down the $\cl K, \cl K^*$ wires. Up to reordering the input tensor factors, we get exactly $Q^{\perp} (\tilde f \otimes \tilde g) (\frob{\doub(\ell)}\otimes P) = 0$.
    \ctikzfig{graphical\_gymnastics}
    But this is zero exactly when the righthand square holds. All steps were invertible, so we also have the converse implication.
    
\end{proof}

\begin{remark}[$\doub$ constructs a functor]
    It is worth noting that the mapping $\doub$ from Proposition \ref{prop:1dim} leads to a functor from \fhilb\ to \qrel, defined on objects by $\cl H \mapsto Z_{\cl H}$ (or just $(\cl H)$ in Kornell's notation) and on morphisms by $\ell \mapsto \frob{\doub \ell}$. This is simply the functor $F$ from Selinger's CPM construction \cite{Sel07} composed with the range projection as a Schur-multiplier, so that the resulting maps are Schur-idempotent. That is, $\doub(\ell) = [ F\ell]$.
\end{remark}

Now that we know all squares are equivalent to one-dimensional squares, we will provide an alternate, useful characterization of squares in terms of incidence operators. We first establish a partial order on incidence operators (by thinking of them as Schur-projectors onto spaces of linear maps). We write $\varphi \leq_{\schur} \psi$ if $\varphi \schur \psi = \varphi$. Note that $\varphi \leq_{\schur} \psi$ iff $\frob\varphi \leq \frob \psi$ in the usual partial order on projectors. \\

\noindent
\begin{minipage}{\textwidth}
 \begin{prop} \label{prop:sqleq} Let $f: X\to A, g: Y\to B$ be (1-dimensional quantum) functions and $\varphi: X \to Y, \psi: A \to B$ be incidence operators. The following are equivalent:
\begin{enumerate}
    \item \label{it:sq} The given horizontal and vertical morphisms form a square labelled by $1_{\bb C}$. In other words, $(\frob \psi)^\perp(f \otimes g) \frob \varphi =0$.
    \item \label{it:leq} $[g \varphi f^\dagger]\leq_{\schur} \psi$.
\end{enumerate}
\end{prop}
\end{minipage}

\begin{proof}
    The equivalence is shown via equivalence to a third statement,
    $$(\frob{\psi})^\perp \frob{g \varphi f^\dagger} = 0. $$
    Equivalence of the third statement to Item \ref{it:leq} follows by examining range containments. For the other equivalence, note that by comultiplicativity of quantum functions,
    $$\frob{g \varphi f^\dagger} = (f \otimes g) \frob \varphi (f^\dagger \otimes g^\dagger).$$ We then have
    $$\ran(\frob{g \varphi f^\dagger}) = \ran((f \otimes g) \frob \varphi (f^\dagger \otimes g^\dagger)) = \ran((f \otimes g) \frob \varphi),$$
    where the last equality follows from the same argument as the range containment argument of Proposition \ref{prop:pasting}.
    This shows that the third statement is equivalent to Item \ref{it:sq}.
\end{proof}

In fact, taking the subspace perspective on quantum relations, Proposition \ref{prop:sqleq} just says that viewing all of $f, g, P, Q$ as quantum relations in the sense of Kornell, 1-dimensional squares in \dqrel\ are equivalent to particular two-cells in \qrel, given by $g P f^\dagger \implies Q$, where $g,f$ are functions, and $gP f^\dagger$ is the composition of subspaces of linear maps.

\subsection{Composition} \label{sec:compose}

Vertical composition in \dqrel\ is composition of quantum functions as given in \cite{MRV18}, which is composition on the quantum set tensor legs and the tensor product on the auxiliary Hilbert spaces. The identity quantum function on $X$ is $(\id_X, \bb C)$.

\begin{remark}[Composition of quantum relations]
    The usual composition of classical binary relations can be calculated by multiplying corresponding 0-1 incidence matrices and then renormalizing each coefficient, or equivalently, by taking the Schur-projection onto the support of the result. This is an associative operation, as differently weighting (nonzero) entries in the intermediate step doesn't affect the support of the final output. In the wider setting of quantum relations, composition $Q\odot P$ can be similarly defined as composition of the underlying incidence operators $\psi \circ \varphi$ where $Q = \frob{\psi}, P = \frob{\varphi}$, followed by a Schur-projection onto the `support' of the result. This operation is similarly associative. The details of this associativity are given by Daws in \cite{Daw26} where quantum relations take shape as subspaces or incidence (adjacency) operators, as well as by Verdon in \cite{Ver24} where quantum relations are bimodule maps similar to those here, but in an undoubled framework, in the sense of Section \ref{sec:perspec}. We now demonstrate composition in our framework.
\end{remark}

Horizontal composition of quantum relations $P: X\relto Y$ and $Q: Y\relto Z$ is defined in two steps. The first step comes from composing the underlying projections to get a positive operator (which is an $X$-$Z$ bimodule map by definition)
$$Q \tilde{\odot} P := (1_Y^\dagger m_Y)_{23}(P \otimes Q)(m_Y^\dagger 1_Y)_{23} = \resizebox{!}{2em}{\input{horiz\_comp.tikz}}$$
where $\dagger$ is the Hilbert space adjoint and $1_Y, m_Y$ are the unit and multiplication maps for the quantum set $Y$. The subscript $\Box_{23}$ is leg-numbering notation, indicating to apply the given maps on tensor legs $2, 3$ and identity elsewhere. In words, the horizontal composition is the tensor product of the projections $P$ and $Q$, with the $Y$ legs traced out. 

The tilde on top of the $\tilde{\odot}$ indicates that this is a temporary object, which we will now use in order to define horizontal composition. Given a finite-dimensional Hilbert space $\cl H$ and a self-adjoint operator $T$ on $\cl H$, denote by $[T]$ the orthogonal projection onto the range of $T$. Now define the horizontal composition $Q \odot P$ to be
$$Q\odot P := [Q \tilde{\odot}P]$$

As remarked above, this is equivalent to other notions of composition of quantum relations, as one may encounter in the works of Weaver, Kornell, Verdon, and Daws. Note that in the spirit of \cite{Daw26}, we could also have dropped Schur-idempotency and chosen our horizontal morphisms to be $\frob{\varphi}$ for $\varphi$ any CP map. Then our composition would be happily free of the renormalization step, and our horizontal hom sets would be much bigger. The tradeoff would be that in that larger setting, quantum relations are recovered from an equivalence relation on the horizontal hom sets. We have presently chosen to work with the smaller category with uglier composition that more closely mirrors \drel.

Well-definedness of composition follows from equivalence to other frameworks. In any case, let us observe in our framework that $Q \odot P$ is an $X$-$Z$ bimodule map. To do that, we use a slightly more general lemma, with the proof given in Appendix \ref{ap:pfs}.

\begin{lemma}\label{lem:bimod}
Let $\cl H$ be a finite-dimensional Hilbert space that is also an $X$-$Z$ bimodule. $B: \cl H \to \cl H$ be a self-adjoint operator that is also an $X$-$Z$ bimodule map. Then $[B]$ is an $X$-$Z$ bimodule map as well.
\end{lemma}

Applying the above lemma, we now have that the composition $Q \odot P = [Q \tilde\odot P]$ produces a quantum relation.

The identity on $X$ for horizontal composition is given by the Frobenius composite $\frob X$.
\ctikzfig{frob}

Due to the bimodule-map property of $P, Q$, we also have the following less symmetric expressions for $Q\tilde\odot P$. $$Q \tilde\odot P = (1_{Y\otimes Y}^\dagger )_{23}(P \otimes Q)(m_Y^\dagger 1_Y)_{23}$$
and
$$Q\tilde\odot P = (1_Y^\dagger m_Y)_{23}(P \otimes Q)( 1_{Y\otimes Y})_{23}$$

Vertical composition of squares (\textit{vertical pasting}) is given by
\input{vert.tikz}

The vertical identity square for $P: X\relto Y$ is then given by
\input{vert\_id.tikz}

Horizontal composition of squares (\textit{horizontal pasting}) is given by
\begin{equation}\label{eq:horiz}
    \input{horiz.tikz}
\end{equation}

The horizontal identity square for $(f,\cl H): X\to A$ is then given by
\input{horiz\_id.tikz}

\begin{prop}\label{prop:pasting}
    Vertical and horizontal pasting are well-defined mappings, in that the result is again a square.
\end{prop}

To prove this proposition, we will use a lemma, giving us an equivalent characterization of one-dimensional squares, in terms of an operator inequality of self-adjoint operators.

\begin{lemma}\label{lem:ineq}
The following are equivalent:
\begin{itemize}
    \item \input{sq1.tikz}
    \item $(f \otimes g) P (f \otimes g)^\dagger \leq Q$
\end{itemize}
\end{lemma}

\begin{proof}
    Let $T:= f \otimes g$. Given that $T^\dagger$ is a unital $*$-homomorphism and $P$ is a projector, we have (in the operator norm) \begin{equation*}||TP(TP)^\dagger|| = ||TP||^2 \leq ||T||^2 ||P||^2 \leq 1 \end{equation*}
    Therefore, $(TP)(TP)^\dagger \leq \id$.
    In the forward direction, given we have the square, then $QTP = TP$. It follows that
    \begin{equation*}
        TPT^\dagger = QTP (TP)^\dagger Q \leq Q \id Q = Q
    \end{equation*}
    In the reverse direction,
    $$0 \leq Q^\perp TPT^\dagger Q^\perp \leq Q^\perp Q Q^\perp = 0$$
    so $Q^\perp TP = 0$, so we have the square.
\end{proof}

\begin{proof}[Proof of Proposition \ref{prop:pasting}]
    Vertical pasting is well-defined due to transitivity of containment under pushforwards. This is also somewhat immediate by the graphical definition of squares.

    For horizontal pasting, first consider one-dimensional quantum functions ($\cl H = \cl K = \cl L = \bb C$). Refer to the horizontally composable squares in \eqref{eq:horiz}. Let $F:= f\otimes h$ and $P:= P_2 \tilde\odot P_1$, $Q:= Q_2 \tilde \odot Q_1$. We will first show $ F P F^\dagger \leq Q$. All inequalities used here are with respect to the usual partial order on self-adjoint operators, given by $F \leq G$ iff $G-F \geq 0$. 

    We have the following inequality, using the properties of quantum functions and quantum relations, as well as the fact that $\frob X \leq \id_X \otimes \id_X$.

    \ctikzfig{pf\_horiz\_leq1}

    But then, we have that
    \ctikzfig{pf\_horiz\_leq2}

    where the first inequality is the one shown in the previous line, and the second uses the two original squares, Lemma \ref{lem:ineq}, and the fact that inequality of self-adjoint operators is preserved under tensor products and conjugation.
    
    So, we have $FPF^\dagger \leq Q$. But recall that $P, Q$ are not our final quantum relations for the resulting square, but rather the result of the naive algebraic composition of $P_1, P_2$ (respectively $Q_1, Q_2$). We cannot directly apply Lemma \ref{lem:ineq} again.

    Instead, we reason about ranges and use the fact that $P$ has a square root $P^{\frac{1}{2}}$.
    \begin{align*}
        \ran(F[P]) &= \ran (FP) = \ran (FP^{\frac{1}{2}}) = \ran (FP^{\frac{1}{2}} (FP^{\frac{1}{2}})^\dagger)\\
        &= \ran(FPF^\dagger) \subseteq \ran Q = \ran [Q]
    \end{align*}

    Therefore, $[Q] F[P] = F[P]$ and so we have the desired square.

    Now, if we have higher-dimensional quantum functions, we can paste the corresponding one-dimensional squares from Proposition \ref{prop:1dim}. Then, we can use the fact that $\doub(m\circ \ell) = [\doub(m) \circ \doub(\ell)]$. This allows us to compute
    \begin{align*}
        (\frob{\doub(m)} \otimes P_2) \odot (\frob{\doub(\ell)} \otimes P_1) 
        &= (\frob{\doub(m)} \odot \frob{\doub(\ell)}) \otimes (P_2 \odot P_1)\\
        &= \frob{[\doub(m)\circ \doub(\ell)]} \otimes (P_2 \odot P_1) \\
        &= \frob{\doub(m \circ \ell)} \otimes (P_2 \odot P_1)
    \end{align*}
    Then, we have a square in the correct form, so can again apply Proposition \ref{prop:1dim} in the other direction to conclude that the original pasting was well-defined.
\end{proof}

\begin{prop}
    Vertical and horizontal composition are compatible, in that composing the windowpane shape can be done first vertically then horizontally, or vice versa, to yield the same result.
\input{window.tikz}
\end{prop}

\begin{proof}
    To see that the resulting square is the same, first note that the linear map labelling the square is given by $(m_2 \circ m_1) \otimes (\ell_2 \circ \ell_1)$ when first composing horizontally, and by $(m_2 \otimes \ell_2) \circ (m_1 \otimes \ell_1)$ when first composing vertically. By the interchange law of the monoidal product of \fhilb, these linear maps are equal.

    Because horizontal composition doesn't change the outer vertical morphisms, the left and right boundaries of the square are given by $(f_2 \circ f_1, \cl H_2 \otimes \cl H_1$ and $(h_2 \circ h_1, \cl L_2 \otimes \cl L_1)$ regardless of the order of square-composition.

    The same argument holds for the outer horizontal morphisms, which under either order of composition gives $P_2 \odot P_1$ as the top boundary and $R_2 \odot R_1$ as the bottom boundary.
    
\end{proof}

\section{Symmetric monoidal structure}\label{sec:monoidal}
The double category \dqrel\ is a symmetric monoidal double category. 
The tensor product of squares
\input{two\_squares.tikz}
is given by
\input{tensor\_squares.tikz}

The monoidal unit square is given by
\input{tensor\_unit.tikz}
where 1 is the quantum set given by $\mathbb C$ with the usual multiplication and unit $1 \in \bb C$. As required by definition, this is both the horizontal identity square for the identity quantum function $\id_{1}$, as well as the vertical identity square for the identity quantum relation $\frob{1}$. 

This symmetric monoidal structure inherits its properties from the symmetric monoidal structures on both \qset\ and \qrel, which in turn inherit their properties from the symmetric monoidal structure on \fhilb.

One can formally verify that the described tensor product gives \dqrel\ a well-defined symmetric monoidal structure by checking the ten conditions listed in \cite{Shu10}, most of which come for free from \fhilb.

\section{Dagger structure} \label{sec:ddagger}

There is a dagger structure on \dqrel, transforming squares as follows:

\ctikzfig{ddagger}

The dagger here is represented by a double dagger (as this is a double-categorical dagger), so as not to confuse $P^\ddagger$ (the dagger of a quantum relation here) and $P^\dagger$ (the dagger of $P$ as a linear map in \fhilb).

In words, the dagger is the identity on objects and quantum functions, and is a reversal map on quantum relations. The dagger here is the usual \fhilb\ dagger at the level of squares. 

\begin{description}
    \item[Objects] $X^\ddagger := X$
    \item[Vertical morphisms] $(f, \cl H)^\ddagger := (f, \cl H)$
    \item[Horizontal morphisms] $P^\ddagger := P^*$ where if $P:X\otimes Y \to X \otimes Y$ is the underlying bimodule map of the quantum relation, then $P^*$ is the transpose of that linear map coming from the canonical duality of \fhilb. To visualize this reversal map, the string diagram is \ctikzfig{ddagger\_P}
    where we point the box around $P$ in the other direction (as is common in  graphical languages) to evoke straightening the cups and caps introduced by the transpose.
    \item[Squares] $\ell^\ddagger:= \ell^\dagger$
\end{description}

\begin{prop}
    The dagger $\ddagger$ is a horizontally contravariant, involutive double-endofunctor on \dqrel\ that is the identity on objects and vertical morphisms.
\end{prop}

\begin{proof}
   On objects and vertical morphisms, $\ddagger$ is the identity functor. On horizontal morphisms, it is the contravariant functor that reverses relations but is identity on objects. 
   To see that this is indeed a functor, we need to verify that $(Q \odot P)^\ddagger = P^\ddagger \odot Q^\ddagger$. To this end, let $\psi, \varphi$ be incidence operators so that $Q = \frob \psi$ and $P = \frob \varphi$. Recall that brackets around a bipartite bimodule operator indicates the unique orthogonal projection onto its range. We will overload this notation and also use brackets around an arbitrary linear map (candidate incidence operators) to indicate the unique real Schur-projection onto its range as a (left) Schur multiplier. The overloading is reasonable in this context because we have $\frob{[t]} = [\frob t]$ for any linear map $t$. Then
   \begin{align*}
       (\frob \psi \odot \frob \varphi)^\ddagger &= [\frob{\psi \circ \varphi}]^\ddagger = \frob{[\psi \circ \varphi]}^\ddagger = \frob{[\psi \circ \varphi]^\dagger}
   \end{align*}
    At the same time
    \begin{align*}
       \frob \varphi^\ddagger \odot \frob \psi^\ddagger &= \frob {\varphi^\dagger} \odot \frob {\psi^\dagger} = [\frob{\varphi^\dagger \circ \psi^\dagger}] = \frob{[\varphi^\dagger \circ \psi^\dagger]} = \frob{[(\psi \circ \varphi)^\dagger]}
   \end{align*}
   Let $t: X \to Y$ be a linear map. We will show $[t]^\dagger = [t^\dagger]$ to complete the present proof.
   First note that $[t]^\dagger$ is real because $[t]$ is real. Also, $[t]^\dagger$ is a Schur-idempotent:
   \begin{equation*}
   [t]^\dagger \schur [t]^\dagger = ([t] \schur [t])^\dagger = [t]^\dagger
   \end{equation*}
   Finally, let us see what the left Schur-multiplier range of $[t]^\dagger$ is.
   \begin{align*}
       \ran [t]^\dagger &= \left\{ [t]^\dagger \schur s \mid s: Y\to X  \right\}\\
       &=  \left\{ ([t] \schur s^\dagger)^\dagger \mid s: Y\to X  \right\}\\
       &=  \left\{ ([t] \schur r) \mid r: X\to Y  \right\}^\dagger\\
       &= (\ran [t])^\dagger = (\ran t)^\dagger\\
       &=  \left\{ (t \schur r) \mid r: X\to Y  \right\}^\dagger\\
       &=  \left\{ (t^\dagger \schur s) \mid s: Y\to X \right\}\\
       &= \ran t^\dagger       
   \end{align*}
   Therefore, $[t]^\dagger$ is the unique real Schur-idempotent with range equal to range of $t^\dagger$, so $[t^\dagger] = [t]^\dagger$.
   Setting $t=\psi \circ \varphi$ completes the proof that $(Q \odot P)^\ddagger = P^\ddagger \odot Q^\ddagger$.

    Similarly, $\ddagger$ preserves horizontal identities, $\frob X$, because $(\frob X)^\ddagger = \frob {\id_X^\dagger} = \frob X$.

    Preservation of vertical and horizontal pasting follow from the distributive properties of the \fhilb\ dagger over tensor products and over composition. 
    
    It's clear that $\ddagger$ preserves horizontal and vertical identity squares, given the preservation of identity morphisms.

    The involutivity of $\ddagger$ on quantum relations is inherited from involutivity of $\dagger$.
\end{proof}

Parts of the above proof could alternately have relied on  \cite[Proposition 3.5]{Ver24}, which in our notation implies that the mapping $t \mapsto \frob{[t]}$ is a dagger functor for CP maps $t:X \to Y$. 

The author is not aware of a definition in the current literature for dagger structure on a double category, but would like to suggest that the double dagger used here should fit any such definition.

\begin{remark}[Double dagger structure]
The $\ddagger$ structure on \dqrel\ may be related to \cite[Definition 5.1]{dagNcats} of bi-involutive bicategory but it's unclear how to extend that definition to double categories.

Rather, what happens here is the following. There are two equivalent ways to decompose \dqrel\ as a category internal to $\textbf{Cat}$. We can let $D_0$ be quantum sets $X, Y$ and relations $P:X \relto Y$, and $D_1$ be quantum relations $P, Q$ with triples $(f, \ell, g): P \to Q$. In this decomposition, $\ddagger$ is a standard dagger functor on $D_0$, but is a covariant involution on $D_1$ and is not identity on objects (akin to conjugation in \fhilb). 

Alternatively, we can let $C_0$ be quantum sets $X,A$ and functions $f:X \to A$ and $C_1$ be quantum functions $f, g$ with triples $(P, \ell, Q): f \to g$.  In this decomposition, $\ddagger$ is the identity functor on $C_0$ and is a standard dagger functor on $C_1$. 
\end{remark}

\section{Compact closed structure}
\label{sec:dduals}

There is a duals structure $\square^{\bigstar}$ on \dqrel, transforming squares as follows:
\ctikzfig{ddual}

The duals functor is represented here by a big star, so as not to confuse $P^\bigstar$ (the dual of a quantum relation here) and $P^*$ (the dual/transpose of $P$ as a linear map in \fhilb).

In words, the duals functor takes quantum sets to their opposite quantum sets, quantum functions to their conjugates, and is a second kind of reversal map on quantum relations, essentially twisting them. The duals functor is the usual \fhilb\ duals functor at the level of squares. 

\begin{description}
    \item[Objects] $X^\bigstar := \op X$, the opposite quantum set (same Hilbert space, with multiplication precomposed with a swap).
    \item[Vertical morphisms] $(f, \cl H)^\bigstar := (f_*, \cl H^*)$
    \item[Horizontal morphisms] $P^\bigstar := \sigma P \sigma^\dagger$ where if $P:X \relto Y$ is a quantum relation then $\sigma = \sigma_{X,Y}$ is the tensor swap map in \fhilb. To visualize this reversal map on quantum relations, the string diagram is \ctikzfig{ddual\_P}
    \item[Squares] $\ell^\bigstar:= \ell^*$
\end{description}

Note that when $X, Y$ are classical, $P^\ddagger = P^\bigstar$.

\begin{prop}
    The star $\square^\bigstar$ is a horizontally contravariant involutive double-endofunctor on \dqrel.
\end{prop}

\begin{proof}
    Well-definedness of $\square^\bigstar$ can be checked via graphical manipulation.
    On objects and vertical morphisms, $\square^\bigstar$ is the covariant conjugation functor from \qset. On horizontal morphisms, it is contravariant.
    To verify horizontal composition is preserved, one can verify graphically that $(Q \tilde\odot P)^\bigstar = P^\bigstar \tilde\odot Q^\bigstar$, by sliding $Q, P$ past each other and using symmetry of the quantum set $Y$. The fact that $(Q \odot P)^\bigstar = P^\bigstar \odot Q^\bigstar$ follows from the following observation. Given a projector $P$, $\sigma P \sigma^{\dagger}$ is a projector, so conjugation by a swap commutes with the range projection bracket.
    
    The star $\square^\bigstar$ preserves horizontal identities, $\frob X$. Indeed, $(\frob X)^\bigstar= \frob {\op X}$.
    
    Preservation of vertical and horizontal pasting follow from the distributive properties of the \fhilb\ duals functor over tensor products and over composition. 
    
    It follows from the definition and preservation of identity 1-morphisms that $\square^\bigstar$ preserves horizontal and vertical identity squares, in that $\id_{f}^\bigstar = \id_{f^\bigstar}$ and $\id_P^\bigstar = \id_{P^\bigstar}$.

    Finally, $\square^\bigstar$ is involutive on quantum sets, quantum functions, and squares because opposite algebra, $\square_*$, and $\square^*$ are involutive in \fhilb. Involutivity on quantum relations follows from the fact that conjugation by a swap is involutive.
\end{proof}

As in the case of the dagger, there is no consensus in the literature on the definition of a compact-closed double category. One might expect, when considering a horizontal duality like this, to witness the duality using unit and counit squares for each vertical morphism.

Indeed, for any vertical morphism $f = (f, \cl H)$, we have a unit square
$$\eta_f := \quad \input{star\_unit\_qfunc.tikz}$$
and a counit square
$$\epsilon_f :=\quad \input{star\_counit\_qfunc.tikz}$$
satisfying the snake equations at the level of squares:
$$(\epsilon_f \otimes \id_f )\odot (\id_f \otimes \eta_f) = \id_f$$
as well as
$$(\id_{f^\bigstar} \otimes \epsilon_f  )\odot (\eta_f \otimes \id_{f^\bigstar}) = \id_{f^\bigstar}.$$

Note that $\eta_f^\bigstar = \epsilon_{f}$.
\section{Compatibility of dagger and duals}
\label{sec:compat}

In the previous two sections, we introduced two basic involutions on quantum relations. The dagger $\square^\ddagger$ and dual $\square^\bigstar$ are double-categorical analogues of the dagger and the Hilbert space dual in \fhilb. Logically, the $\square^\ddagger$ and the $\square^\bigstar$ both extend reversal of binary relations. 

In order to satisfy an eventual definition of a dagger-compact double category, there must be compatibility between the dagger and duals structure. We have the following two notions of compatibility.

\begin{enumerate}
    \item We will show that $\square^\ddagger$ and $\square^\bigstar$ commute as functors, in the sense that composing them in either direction results in the same double-endofunctor which we will refer to as conjugation.
    \item We also have that the dagger here takes unit squares to counit squares. Indeed, one can quickly compute that $\eta_f^\ddagger = \epsilon_{f^\bigstar}$.
\end{enumerate}

To see that the functors commute, we will show that they both compose to the same functor. First applying $\square^\bigstar$ then $\square\ddagger$ gives
\ctikzfig{ddagger\_ddual}

Composing in the other direction, we get
\ctikzfig{ddual\_ddagger}

These compositions result in the same transformation of the original square, modulo checking that $P^{\bigstar\ddagger}= P^{\ddagger\bigstar}$, which follows by planar isotopy of the corresponding string diagrams (swap can slide around cups/caps).

Now that we have shown the compatibility of these involutions (giving us a third involution), let us understand what they do at the level of the underlying CP map of a quantum relation, both algebraically and graphically. 

Begin with $P: X \relto Y$, and write $P = \frob\varphi$.

\ctikzfig{q\_relation}

Applying the dagger gives us $(\frob\varphi)^\ddagger = \frob{\varphi^\dagger}$

\ctikzfig{ddagger\_relation}

which we can see is a quantum relation $Y \relto X$.

On the other hand, applying the duals functor gives us $(\frob\varphi)^\bigstar = (\frob{\varphi^\dagger})_*$

\ctikzfig{ddual\_relation}

which we can see is a quantum relation $\op Y \relto \op X$. In the diagram, we represent the opposite quantum set with a filled (as opposed to empty) trivalent vertex for multiplication/comultiplication.

We already showed that composing the dagger and dual in either order gives us one more involution, which we can denote by $\square_\bigstar$ (in keeping with the usual categorical notation for the composition of dagger and duals), resulting in

\ctikzfig{dconj\_relation}

which gives us the final missing type of quantum relation $\op X \relto \op Y$.

\section{Complementation}

Let \dqrel$^\times$  be the subcategory of \dqrel\ with vertical arrows restricted to quantum bijections. On \dqrel$^\times$, there is a vertically contravariant, identity-on-objects, involutive double-endofunctor we will call complementation and denote by $\comp$. Complementation extends the classical complement.

Complementation is defined as follows\dots

\begin{description}
    \item[Objects] $\comp X := X$
    \item[Vertical morphisms] $\comp (f, \cl H) := (\overline f, \cl H^*)$ where $\overline f$ is $f^\dagger$ with a partial transpose applied to the $\cl H$ legs, as defined in \cite[Theorem 4.8]{MRV18}.
    \item[Horizontal morphisms] $\comp P := P^{\perp} = \id_{XY} - P$ where $P:X \relto Y$. Note that $\id_{XY} =  \frob {J_{XY}}$. Here $J_{XY} = J_X \otimes J_Y$ and $J_X:= 1_X 1_X^\dagger $. Note also that $\comp P$ is just the orthogonal complement of $P$ thought of as a projection in $\mathrm{End}(X\otimes Y)$.
    \item[Squares] $\comp \ell:= \ell_*$
\end{description}
Note that $\overline f$ is a quantum function iff $f$ is a quantum bijection, hence the restriction to \dqrel$^\times$.

Let's see that $\comp$ maps squares to squares:
\begin{align*}
    \comp P (\overline f\otimes_{\ell_*}\overline g)  \comp Q &= (\overline f\otimes_{\ell_*}\overline g)   \comp Q - \left(P   (\overline f\otimes_{\ell_*}\overline g)  - P   (\overline f\otimes_{\ell_*}\overline g)   Q\right)\\
    &= (\overline f\otimes_{\ell_*}\overline g)   \comp Q - 0 = (\overline f\otimes_{\ell_*}\overline g)   \comp Q 
\end{align*}
The term that evaluates to $0$ is the partial transpose of $((f\otimes_\ell g)P - Q(f\otimes_\ell g)P)^\dagger$, which is the dagger of the defining equation for the original square.

\begin{remark}[Compatibility with dagger and duals] One can directly verify that complementation commutes with $\square^\ddagger$ and $\square^\bigstar$ on \dqrel$^\times$. The computation is almost identical to that of Section \ref{sec:compat}.
\end{remark}

\section{Companions and conjoints}

In \dqrel, we have that 1-dimensional quantum functions admit companions and conjoints. (Note that 1-dimensional $f$ are real and Schur-idempotent). In that case, given a vertical morphism $f = (f, \bb C)$, it's straightforward to check that $f$ has companion $\frob f$, and $f$ has conjoint $\frob {f^\dagger}$. Furthermore, the dagger $\ddagger$ takes companions to conjoints and vice versa.

To be precise, we mean that there are (rank-one) squares witnessing the above companion and conjoint relationships, labelled by linear maps $\ell,m: \bb C \to \bb C$, so equivalently, labelled by scalars. These scalars must satisfy $m\ell = 1$. If we furthermore ask our squares to be isometries, every 1-dimensional $f$ has a unique isometric companion and conjoint (with $m = \ell = 1$).

In other words, we have the following. Let \dqrel$_1$ be the subcategory of \dqrel\ restricted to only 1-dimensional quantum functions.

\begin{prop}
\dqrel$_1$ is a proarrow equipment.
\end{prop}

\begin{remark}[Higher rank squares]
    One may ask if higher dimensional quantum functions admit companions and conjoints as well. Inspecting the definitions suggests that in order to get higher-rank companions and conjoints, one might consider weakening the unit squares for horizontal morphisms to allow composition to "higher rank units", or defining companion/conjoint families instead of pairs -- squares that sum to the identity square. One could also try to extend the class of horizontal morphisms, to include families of quantum relations over an ancillary Hilbert space (similar to how quantum functions are families of 1-dimensional quantum functions).
\end{remark}

\section{Recovering {\qset} and {\qrel}}

It is worth noting that the double category \dqrel\ recovers two known 2-categories of quantum functions and quantum relations.
\begin{prop}
The vertical 2-category of \dqrel\ is equivalent to the 2-category \qset\ introduced in \cite{MRV18}.
\end{prop}

\begin{proof}
It's clear that the objects and 1-morphisms are identical. The 2-morphisms of \cite{MRV18} are intertwiners of quantum functions. Indeed, a 2-morphism $\ell: (f,\cl H) \Rightarrow (g,\cl K)$ in the vertical 2-category is given by
\ctikzfig{intertwiner}
which is a linear map $\ell: \cl H \to \cl K$ so that $(f \otimes_\ell g)\frob X \leq \frob A$. Using the fact that the quantum functions are comultiplicative, one can show all intertwiners of $f$ and $g$ satisfy this condition. On the other hand, given the above square, it follows from applying some units and counits, and using counitality of $f$ and $g$, that $\ell$ is an intertwiner of $f$ and $g$. So both 2-categories also have the same 2-morphisms.\
\end{proof}

It's worth noting that the symmetric monoidal and dagger and compact closed structures are mapped in a sensible way by this equivalence. The monoidal structure of \qset\ is recovered. The duals functor $\square^\bigstar$ sends intertwiners in \qset\ to their conjugates (intertwining the conjugate functions on the opposite quantum sets), and the dagger $\square^\ddagger$ sends intertwiners in \qset\ to their dagger-duals.

\begin{prop}
The horizontal 2-category of \dqrel, restricted to isometric squares, is equivalent (as a 2-category with dagger and duals structures) to the full subcategory \fqrel\ of finite-dimensional quantum sets in the 2-category \qrel\ of \cite{Kor20}.
\end{prop}

\begin{proof}
    In both \fqrel\ and our horizontal 2-category, the objects are finite-dimensional quantum sets. The 1-morphisms of both \fqrel\ and the horizontal 2-category in question are quantum binary relations -- our definition of which is shown in \cite{MRV18} to be equivalent to Weaver's definition in the finite dimensional setting, which is also used by Kornell to define \qrel.

    Now we will show the 2-morphisms also agree. An isometric 2-morphism $\ell: P \Rightarrow Q$ in the horizontal 2-category is given by
    \ctikzfig{pushforward}
    which is a linear map $\ell: \bb C \to \bb C$ (equivalently, $\ell \in \bb C$) satisfying $\ell P \leq \ell Q$. The only isometries here are given by the unit circle. Up to a phase, we get $P \leq Q$ which is the same as Kornell's partial order on quantum binary relations.
    
    The monoidal, dagger, and duals structures in \dqrel\ get sent precisely to those described in \cite[Section 3]{Kor20}.
\end{proof}

\section{Some applications to quantum graphs and quantum games}
\label{sec:app}

We will now see that we can use squares in \dqrel\ to study many relevant properties of quantum graphs (as presented in \cite{MRV18}, known to be equivalent to more operational and operator algebraic definitions) and quantum games (as presented in \cite{Gol26}, and known to be strongly related to other more operational and operator algebraic definitions as presented in \cite{Cha26}).

This section does not present a broad list of applications. Rather, it is meant to suggest to those interested in quantum graphs, quantum nonlocal games, or other finite constructions in quantum information theory, that this framework sees relevant structure and may be helpful for comparing or suggesting quantizations of classical definitions.

\subsection{Quantum games live in \dqrel}

An equivalent definition of the quantum games of \cite{Gol26} is the following.

\begin{defn}
    A \emph{rule operator} $\lambda$ for a quantum game is the incidence operator of a quantum relation $\frob\lambda: X \otimes Y \relto A \otimes B$.
\end{defn}

A joint finite-dimensional strategy for the players is a quantum function (so a vertical morphism) $s: X \otimes Y \to_{\cl H} A \otimes B$. To make $s$ realizable nonlocally, we need further conditions. For example, to come from the quantum tensor class, we would have that $s$ factors as $e \otimes f$ where $e: X \to _{\cl H_A} A$ and $f: Y \to_{\cl H_B} B$, with $\cl H = \cl H_A \otimes \cl H_B$.

\begin{prop}
    The joint strategy $s$ is perfect for $\lambda$ iff 
    \ctikzfig{perf\_strat}
\end{prop}

In the \dqrel\ framework it's notationally cleaner to represent finite-dimensional quantum tensor strategies in the commuting operator framework. In finite dimensions, these frameworks are equivalent. In that case, $s = e \otimes _\cl H f$ where both $e, f$ are quantum functions over the same Hilbert space $\cl H$. Then, for instance, we can represent synchronous strategies in \dqrel.
\begin{prop}
    The strategy $e \otimes_{\cl H} f$ is synchronous iff
    \ctikzfig{sync\_strat}
\end{prop}

The proofs of the above propositions are immediate from graphical manipulation of the definitions.

A correlation between quantum sets is defined to be a channel (a trace-preserving CP map). The theory of quantum games invites a larger version of \dqrel\ where the vertical morphisms are (entanglement assisted) channels, to facilitate studying correlations at a probabilistic granularity, instead of needing to use the possibilistic support. Currently in \dqrel, we can only talk about possibilistic properties of correlations. For instance, whether or not a correlation is perfect for a given game depends only on its support and not on its range of values.

\begin{prop}
The correlation $p: X\otimes Y \to A \otimes B$ is perfect for the game $\lambda$ iff
\ctikzfig{perf\_corr}
\end{prop}

\subsection{Quantum graphs live in \dqrel}

\begin{defn}[Quantum graph, \cite{MRV18}]\label{def:qgraph}
    A \emph{quantum graph} on a quantum set $X$ is a linear map $A:X\to X$ satisfying 
    \begin{align*}
        &\input{graph\_idem.tikz}& \textrm{and}\qquad & \input{graph\_self\_conj.tikz}
    \end{align*}
    We say a quantum graph $A$ is
    \emph{undirected} if
    $A = A^\dagger$.
\end{defn}

The quantum set $X$ is a quantum analogue of a vertex set. The above definition via quantum sets implies that we work here with tracial quantum graphs.

On the other hand, one can equivalently define an undirected quantum graph as follows. We say a quantum relation $P$ is symmetric if $P^
\ddagger = P$.

\begin{defn}
A \emph{quantum graph} on a quantum set $X$ is a quantum relation $G: X \relto X$. The quantum graph is \emph{undirected} if $G$ is symmetric.
\end{defn}

Given quantum graphs $G: X \relto X$ and $H: Y \relto Y$, a quantum function $f:X \to_{\cl H} Y$ is a quantum homomorphism exactly when
\ctikzfig{qgraphhom}

Further clarifying and novel applications to quantum graph theory are a topic of work in progress by the author.

\section{Categorical observations}
\subsection{Quantum relations from spans of 1-dimensional quantum functions?}
Spans of 1-dimensional quantum functions don't exactly give relations. Consider classical sets and the perspective of multigraphs. A multigraph decomposes as a span of source and range functions from the edge set. A proper relation then arises from projecting onto the support as a Schur multiplier (our bracketing operation). It seems likely that quantum relations correspond exactly to these equivalence classes of spans.

\subsection{Squares form a Hilbert space}
Notice that our definitions have allowed for $0$ squares, which are vacuous in that they are 2-cells carrying no information about their boundary 1-morphisms. This is not analogous to \drel\ where for any given signature, there either is a square, or there isn't (instead of allowing the $0$ square).

In most applications of \dqrel\ that the author has encountered so far, the linear maps $\ell$ are simply $\id_{\cl H}$. On the other hand, allowing the zero square and defining our squares at this level of generality allows squares of a given signature to themselves form a finite-dimensional Hilbert subspace of $\fhilb(\cl H, \cl K)$. This level of generality also allows us to have arbitrary quantum functions as left and right edges, and in particular to construct unit and counit squares for the duality $\square^\bigstar$.

\section*{Acknowledgements}
At an institutional level, the author would like to acknowledge the support and hospitality of the Mittag-Leffler Institute for her stay while working on  this research. She would also like to thank the Adjoint School of the Applied Category Theory conference for introducing her to double categories at exactly the right time. Finally, she would like to thank the Fields Institute for wonderful writing conditions.

At an individual level, the author is grateful to Nathanael Arkor, Bryce Clarke, Andre Kornell, Gian Luca Spitzer, Dorette Pronk, and Daniel Teixeira for illuminating conversations and helpful remarks. In particular, she would like to thank David Jekel for help with the proof of one-dimensional horizontal pasting (Proposition \ref{prop:pasting} and Lemma \ref{lem:ineq}).

Regarding (minimal) AI use, Gemini 4 was used to edit some style files more efficiently. All of the writing, proofs, and research were done without the use of AI (beyond its unavoidable appearance in web search results). 

\DeclareFieldFormat{doi}{DOI: \href{https://doi.org/#1}{\nolinkurl{#1}}}

\printbibliography

\input{appendix.tex}

\end{document}

%% file: preamble.tex
\usepackage[utf8]{inputenc}
\usepackage[margin=3cm]{geometry}
\usepackage{enumerate}

\usepackage{amsthm}
\usepackage{amsmath}
\usepackage{amsfonts}
\usepackage[mathscr]{eucal}
\usepackage{amssymb}
\usepackage{bbm} 
\usepackage{xcolor}
\usepackage{tikz-cd}
\usepackage{style/quiver}
\usepackage[T1]{fontenc}
\usepackage{xurl}
\usepackage[style=alphabetic, maxbibnames=99, url=false, eprint=false, isbn=false, backend=bibtex]{biblatex}
\definecolor{myBlue}{RGB}{25,132,232}
\definecolor{myGreen}{RGB}{164,180,43}
\definecolor{myPink}{RGB}{208,12,133}
\definecolor{myYellow}{RGB}{255,160,0}
\definecolor{myBrown}{RGB}{173,100,82}
\definecolor{myOrange}{RGB}{245,124,0}
\definecolor{myPurple}{RGB}{178,121,219}
\definecolor{myPlum}{RGB}{123,31,162}
\definecolor{myTeal}{RGB}{0,151,167}

\usepackage[breaklinks]{hyperref}
\usepackage{graphicx}

\definecolor{linkTerracotta}{HTML}{994E36} 
\definecolor{linkTeal}{HTML}{2F6668}       
\definecolor{linkSlate}{HTML}{3B5B73}      
\definecolor{linkPlum}{HTML}{6E4868}       

\hypersetup{ 
}

\hypersetup{
    pdftitle={The double category of quantum relations},
    pdfauthor={Adina Goldberg}, 
    pdfsubject={},
    pdfkeywords={quantum binary relation} {quantum graph} {quantum set} {graphical calculus} {quantum relation}{double category} {dagger compact}{quantum function},
    colorlinks=true,
    linkcolor=linkTerracotta, 
    citecolor=linkTeal,       
    filecolor=linkSlate,      
    urlcolor=linkPlum         
}
\allowdisplaybreaks

\newtheorem{thm}{Theorem}[section] 

\newtheorem{lemma}[thm]{Lemma}
\newtheorem{prop}[thm]{Proposition}

\theoremstyle{definition}
\newtheorem{defn}[thm]{Definition}
\newtheorem{remark}[thm]{Remark}

\newcommand{\bb}[1]{\mathbb{#1}}
\newcommand{\cl}[1]{\mathcal{#1}}

\newcommand{\op}[1]{#1^\mathrm{op}}

\newcommand{\frob}[1]{\Pi_{#1}}
\newcommand{\trqs}[1]{\rlap{\reflectbox{\(\sqrt{\phantom{#1}}\)}}#1\quad}
\DeclareMathOperator{\doub}{\uparrow \downarrow}
\newcommand{\relto}{\mathrel{\ooalign{$\to$\cr\hfil$\shortmid$\hfil}}}
\DeclareMathOperator{\ran}{ran}

\DeclareMathOperator{\id}{Id}

\DeclareMathOperator{\comp}{\neg}
\DeclareMathOperator{\schur}{\star}

\newcommand{\fhilb}{\textbf{FHilb}}
\newcommand{\twofhilb}{\textbf{2FHilb}}
\newcommand{\drel}{$\bb{R}$\textbf{el}}
\newcommand{\qrel}{\textbf{qRel}}
\newcommand{\fqrel}{\textbf{fqRel}}
\newcommand{\qset}{\textbf{QSet}}

\newcommand{\dqrel}{$\bb{Q}$\textbf{Rel}}

\counterwithout{figure}{section}
\numberwithin{table}{subsection}

%% file: style/tikz_master.tikzstyles
\tikzstyle{myBlue}=[draw={rgb,255: red,25; green,132; blue,232}]
\tikzstyle{myBlueFill}=[fill={rgb,255: red,25; green,132; blue,232}]
\tikzstyle{myGreen}=[draw={rgb,255: red,164; green,180; blue,43}]
\tikzstyle{myPink}=[draw={rgb,255: red,208; green,12; blue,133}]
\tikzstyle{myPinkFill}=[fill={rgb,255: red,208; green,12; blue,133}]
\tikzstyle{myYellow}=[draw={rgb,255: red,255; green,160; blue,0}]
\tikzstyle{myYellowFill}=[fill={rgb,255: red,255; green,160; blue,0}]
\tikzstyle{myBrown}=[draw={rgb,255: red,173; green,100; blue,82}]
\tikzstyle{myBrownFill}=[fill={rgb,255: red,173; green,100; blue,82}]
\tikzstyle{myOrange}=[draw={rgb,255: red,245; green,124; blue,0}]
\tikzstyle{myOrangeFill}=[fill={rgb,255: red,245; green,124; blue,0}]
\tikzstyle{myPurple}=[draw={rgb,255: red,178; green,121; blue,219}]
\tikzstyle{myPurpleFill}=[fill={rgb,255: red,178; green,121; blue,219}]
\tikzstyle{myPlum}=[draw={rgb,255: red,123; green,31; blue,162}]
\tikzstyle{myPlumFill}=[fill={rgb,255: red,123; green,31; blue,162}]
\tikzstyle{myTeal}=[draw={rgb,255: red,0; green,151; blue,167}]
\tikzstyle{map}=[myBlue, fill=white, shape=circle, thick, tikzit category=maps, minimum size=20pt, inner sep=1pt, tikzit draw={rgb,255: red,25; green,132; blue,232}]
\tikzstyle{correlation}=[map, myPink, tikzit draw={rgb,255: red,208; green,12; blue,133}, tikzit category=games]
\tikzstyle{game}=[map, myGreen, tikzit draw={rgb,255: red,104; green,159; blue,56}, tikzit category=games]
\tikzstyle{q-func}=[map, myPink, tikzit draw={rgb,255: red,208; green,12; blue,133}, tikzit category=games]
\tikzstyle{frob}=[fill=white, tikzit draw=black, shape=circle, very thick, tikzit category=frobenius, minimum size=4pt, inner sep=0pt]
\tikzstyle{x-frob}=[frob, myYellow, tikzit draw={rgb,255: red,255; green,160; blue,0}, tikzit category=frobenius]
\tikzstyle{dark-x-frob}=[frob, myYellow, myYellowFill, tikzit fill={rgb,255: red,255; green,160; blue,0}, tikzit draw={rgb,255: red,255; green,160; blue,0}, tikzit category=frobenius]
\tikzstyle{y-frob}=[frob, myBrown, tikzit draw={rgb,255: red,173; green,100; blue,82}, tikzit category=frobenius]
\tikzstyle{dark-y-frob}=[frob, myBrown, myBrownFill, tikzit fill={rgb,255: red,173; green,100; blue,82}, tikzit draw={rgb,255: red,173; green,100; blue,82}, tikzit category=frobenius]
\tikzstyle{xy-frob}=[frob, myOrange, ultra thick, tikzit draw={rgb,255: red,245; green,124; blue,0}, tikzit category=frobenius]
\tikzstyle{half-xy-proj}=[xy-frob, shape=rectangle, minimum size=6pt, tikzit draw={rgb,255: red,245; green,124; blue,0}, tikzit category=frobenius, tikzit fill=white, tikzit shape=rectangle]
\tikzstyle{half-xy-proj-flipped}=[half-xy-proj, myOrangeFill, tikzit draw={rgb,255: red,245; green,124; blue,0}, tikzit category=frobenius, tikzit fill={rgb,255: red,245; green,124; blue,0}, tikzit shape=rectangle]
\tikzstyle{twisted-xy-proj}=[myOrange, left color=white, right color={rgb,255: red,245; green,124; blue,0}, tikzit draw={rgb,255: red,245; green,124; blue,0}, shape=rectangle, thin, tikzit category=frobenius, minimum size=8pt, inner sep=0pt, tikzit fill=white, tikzit shape=rectangle]
\tikzstyle{twisted-xy-proj-flipped}=[myOrange, right color=white, left color={rgb,255: red,245; green,124; blue,0}, tikzit draw={rgb,255: red,245; green,124; blue,0}, shape=rectangle, thin, tikzit category=frobenius, minimum size=8pt, inner sep=0pt, tikzit fill={rgb,255: red,245; green,124; blue,0}, tikzit shape=rectangle]
\tikzstyle{a-frob}=[frob, myPurple, tikzit draw={rgb,255: red,178; green,121; blue,219}, tikzit category=frobenius]
\tikzstyle{dark-a-frob}=[frob, myPurple, myPurpleFill, tikzit fill={rgb,255: red,178; green,121; blue,219}, tikzit draw={rgb,255: red,178; green,121; blue,219}, tikzit category=frobenius]
\tikzstyle{b-frob}=[frob, myBlue, tikzit draw={rgb,255: red,25; green,118; blue,210}, tikzit category=frobenius]
\tikzstyle{ab-frob}=[frob, myPlum, ultra thick, tikzit draw={rgb,255: red,123; green,31; blue,162}, tikzit category=frobenius]
\tikzstyle{half-ab-proj}=[ab-frob, shape=rectangle, minimum size=6pt, tikzit draw={rgb,255: red,123; green,31; blue,162}, tikzit category=frobenius, tikzit shape=rectangle]
\tikzstyle{half-ab-proj-flipped}=[half-ab-proj, myPlumFill, tikzit category=frobenius, tikzit draw={rgb,255: red,123; green,31; blue,162}, tikzit fill={rgb,255: red,123; green,31; blue,162}, tikzit shape=rectangle]
\tikzstyle{twisted-ab-proj}=[myPlum, left color=white, right color={rgb,255: red,123; green,31; blue,162}, tikzit draw={rgb,255: red,123; green,31; blue,162}, shape=rectangle, thin, tikzit category=frobenius, minimum size=8pt, inner sep=0pt, tikzit fill=white, tikzit shape=rectangle]
\tikzstyle{twisted-ab-proj-flipped}=[myPlum, right color=white, left color={rgb,255: red,123; green,31; blue,162}, shape=rectangle, thin, tikzit category=frobenius, minimum size=8pt, inner sep=0pt, tikzit draw={rgb,255: red,123; green,31; blue,162}, tikzit fill={rgb,255: red,123; green,31; blue,162}, tikzit shape=rectangle]
\tikzstyle{trap}=[fill=white, myPink, shape=trapezium, thick, tikzit shape=rectangle, trapezium left angle=90, trapezium right angle=60, minimum height=16pt, minimum width=16pt, inner sep=2pt, draw={rgb,255: red,25; green,132; blue,232}, tikzit category=maps]
\tikzstyle{conj}=[trap, trapezium left angle=60, trapezium right angle=90, tikzit draw={rgb,255: red,25; green,132; blue,232}, tikzit shape=rectangle, tikzit category=maps]
\tikzstyle{dagger}=[conj, shape border rotate=180, tikzit draw={rgb,255: red,25; green,132; blue,232}, tikzit shape=rectangle, tikzit category=maps]
\tikzstyle{transpose}=[trap, shape border rotate=180, tikzit draw={rgb,255: red,25; green,132; blue,232}, tikzit shape=rectangle, tikzit category=maps]
\tikzstyle{bra}=[myTeal, fill=white, tikzit draw={rgb,255: red,0; green,151; blue,167}, regular polygon, regular polygon sides=3, tikzit category=maps, inner sep=0pt, minimum size=20pt]
\tikzstyle{ket}=[bra, shape border rotate=180, tikzit draw={rgb,255: red,0; green,151; blue,167}, tikzit category=maps]
\tikzstyle{graph-effect}=[bra, thick, myGreen, tikzit draw={rgb,255: red,104; green,159; blue,56}, tikzit category=games, tikzit shape=rectangle]
\tikzstyle{graph-state}=[ket, thick, myGreen, tikzit draw={rgb,255: red,104; green,159; blue,56}, tikzit category=games, tikzit shape=rectangle]
\tikzstyle{graph-proj}=[map, myGreen, signal, signal to=east, tikzit draw={rgb,255: red,104; green,159; blue,56}, tikzit category=games, tikzit shape=rectangle]
\tikzstyle{graph-proj-conj}=[map, myGreen, signal, signal to=west, tikzit draw={rgb,255: red,104; green,159; blue,56}, tikzit category=games, tikzit shape=rectangle]
\tikzstyle{qrel}=[map, myBlue, signal, signal to=east, signal pointer angle=130, minimum width=40pt, tikzit draw={rgb,255: red,25; green,132; blue,232}, tikzit category=rels, tikzit shape=rectangle]
\tikzstyle{qrel-conj}=[qrel, signal to=west, signal pointer angle=130, tikzit draw={rgb,255: red,25; green,132; blue,232}, tikzit category=rels, tikzit shape=rectangle]
\tikzstyle{lin}=[none]
\tikzstyle{frob-p}=[draw, fill=white, tikzit draw=black, isosceles triangle, isosceles triangle apex angle=60, shape border rotate=0, thick, tikzit category=subsets, minimum size=6pt, inner sep=0pt]
\tikzstyle{x-mult-p}=[frob-p, minimum size=8pt, myYellow, tikzit draw={rgb,255: red,255; green,160; blue,0}, tikzit category=subsets, shape border rotate=270]
\tikzstyle{x-comult-p}=[x-mult-p, tikzit draw={rgb,255: red,255; green,160; blue,0}, tikzit category=subsets, shape border rotate=90]
\tikzstyle{x-mult-p0}=[x-mult-p, tikzit draw={rgb,255: red,255; green,160; blue,0}, tikzit category=subsets, tikzit fill=red]
\tikzstyle{x-comult-p0}=[x-mult-p0, tikzit draw={rgb,255: red,255; green,160; blue,0}, tikzit category=subsets, shape border rotate=90, tikzit fill=red]
\tikzstyle{x-left-p}=[frob-p, myYellow, minimum size=4pt, transform canvas={xshift=-1pt}, tikzit draw={rgb,255: red,255; green,160; blue,0}, tikzit category=subsets, shape border rotate=180]
\tikzstyle{x-right-p}=[frob-p, myYellow, minimum size=4pt, transform canvas={xshift=1pt}, tikzit draw={rgb,255: red,255; green,160; blue,0}, tikzit category=subsets, shape border rotate=0]
\tikzstyle{x-left-p0}=[x-left-p, tikzit draw={rgb,255: red,255; green,160; blue,0}, tikzit category=subsets, tikzit fill=red]
\tikzstyle{x-right-p0}=[x-right-p, tikzit draw={rgb,255: red,255; green,160; blue,0}, tikzit category=subsets, tikzit fill=red]

\tikzstyle{hilbert}=[-, myTeal, thick, tikzit draw={rgb,255: red,0; green,151; blue,167}]
\tikzstyle{hilbert2}=[-, myGreen, thick, tikzit draw={rgb,255: red,148; green,210; blue,75}]
\tikzstyle{x-wire}=[-, myYellow, very thick, tikzit draw={rgb,255: red,255; green,160; blue,0}]
\tikzstyle{y-wire}=[-, myBrown, very thick, tikzit draw={rgb,255: red,173; green,100; blue,82}]
\tikzstyle{xy-wire}=[-, myOrange, line width=2pt, tikzit draw={rgb,255: red,245; green,124; blue,0}]
\tikzstyle{a-wire}=[-, myPurple, very thick, tikzit draw={rgb,255: red,178; green,121; blue,219}]
\tikzstyle{b-wire}=[-, myBlue, very thick, tikzit draw={rgb,255: red,25; green,118; blue,210}]
\tikzstyle{ab-wire}=[-, myPlum, tikzit draw={rgb,255: red,123; green,31; blue,162}, line width=2pt]
\tikzstyle{divider}=[-, thin, dotted]
\tikzstyle{m-wire}=[-, myGreen, very thick, tikzit draw={rgb,255: red,164; green,180; blue,43}]
\tikzstyle{x-primal}=[-, myYellow, very thick, tikzit draw={rgb,255: red,255; green,160; blue,0}]
\tikzstyle{x-dual}=[-, myYellow, very thick, tikzit draw={rgb,255: red,255; green,160; blue,0}]
\tikzstyle{zh-wire}=[-, myTeal, tikzit draw={rgb,255: red,0; green,151; blue,167}, very thick]
\tikzstyle{zk-wire}=[-, myGreen, tikzit draw={rgb,255: red,148; green,210; blue,75}, very thick]

%% file: figs/choi_frob.tikz
\begin{tikzpicture}[scale=0.75]
	\begin{pgfonlayer}{nodelayer}
		\node [style=none] (11) at (-1, 1.25) {};
		\node [style=none] (15) at (-0.5, -1.25) {};
		\node [style=none] (16) at (-0.5, -0.75) {};
		\node [style=none] (20) at (0.5, 1.25) {};
		\node [style=map] (22) at (0, 0) {$t$};
		\node [style=none] (23) at (1, -1.25) {};
		\node [style=none] (24) at (0.5, 0.75) {};
	\end{pgfonlayer}
	\begin{pgfonlayer}{edgelayer}
		\draw [style=x-wire, in=-90, out=180, looseness=0.75] (16.center) to (11.center);
		\draw [style=x-wire] (16.center) to (15.center);
		\draw [style=y-wire, in=90, out=0, looseness=0.75] (24.center) to (23.center);
		\draw [style=y-wire, in=90, out=180] (24.center) to (22);
		\draw [style=y-wire] (24.center) to (20.center);
		\draw [style=x-wire, in=0, out=-90] (22) to (16.center);
	\end{pgfonlayer}
\end{tikzpicture}

%% file: figs/rel_op.tikz
\begin{tikzpicture}
	\begin{pgfonlayer}{nodelayer}
		\node [style=none] (0) at (0, 0) {};
		\node [style=x-frob] (1) at (0, 0.75) {};
		\node [style=none] (2) at (0.5, 1) {};
		\node [style=none] (3) at (0.5, 0) {};
		\node [style=none] (4) at (0, -1) {};
		\node [style=y-frob] (5) at (0.5, -0.75) {};
		\node [style=none] (6) at (0.5, 0) {};
		\node [style=qrel] (7) at (0.25, 0) {$P$};
	\end{pgfonlayer}
	\begin{pgfonlayer}{edgelayer}
		\draw [style=x-wire] (4.center) to (0.center);
		\draw [style=x-wire] (0.center) to (1);
		\draw [style=y-wire] (2.center) to (3.center);
		\draw [style=y-wire] (3.center) to (5);
	\end{pgfonlayer}
\end{tikzpicture}

%% file: figs/1dim_square.tikz
\[\begin{tikzcd}
	{X} & {Y} \\
	{A} & {B}
	\arrow["{P}"{inner sep=.8ex}, "\shortmid"{marking}, from=1-1, to=1-2]
	\arrow["{({f}, {\cl H})}"', from=1-1, to=2-1]
	\arrow["\ell", between={0.3}{0.7}, Rightarrow, from=1-1, to=2-2]
	\arrow["{({g},{\cl K})}", from=1-2, to=2-2]
	\arrow["{Q}"'{inner sep=.8ex}, "\shortmid"{marking}, from=2-1, to=2-2]
\end{tikzcd}
\textrm{\qquad if and only if\qquad }
\begin{tikzcd}
	{Z_{\cl H} \otimes X} & {Z_{\cl K} \otimes Y } \\
	{A} & {B}
	\arrow["\frob{\doub(\ell)} \otimes P"{inner sep=.8ex}, "\shortmid"{marking}, from=1-1, to=1-2]
	\arrow["{({\tilde f}, {\bb C})}"', from=1-1, to=2-1]
	\arrow["1", between={0.3}{0.7}, Rightarrow, from=1-1, to=2-2]
	\arrow["{({\tilde g},{\bb C})}", from=1-2, to=2-2]
	\arrow["{Q}"'{inner sep=.8ex}, "\shortmid"{marking}, from=2-1, to=2-2]
\end{tikzcd}\]

%% file: figs/horiz_comp.tikz
\begin{tikzpicture}
	\begin{pgfonlayer}{nodelayer}
		\node [style=none] (47) at (-1, 0) {};
		\node [style=none] (4) at (-1, 0) {};
		\node [style=none] (5) at (-0.5, 0) {};
		\node [style=none] (21) at (-1, -1) {};
		\node [style=none] (39) at (0.5, 0) {};
		\node [style=none] (40) at (1, 0) {};
		\node [style=none] (42) at (0.5, 0.25) {};
		\node [style=none] (43) at (1, 1) {};
		\node [style=none] (44) at (-1, 1) {};
		\node [style=none] (45) at (-0.5, 0.25) {};
		\node [style=none] (46) at (-1, 1) {};
		\node [style=none] (49) at (1, -1) {};
		\node [style=none] (50) at (0, 0.75) {};
		\node [style=qrel] (41) at (0.75, 0) {$Q$};
		\node [style=qrel] (7) at (-0.75, 0) {$P$};
		\node [style=none] (52) at (0.5, -0.25) {};
		\node [style=none] (53) at (-0.5, -0.25) {};
		\node [style=none] (54) at (0, -0.75) {};
	\end{pgfonlayer}
	\begin{pgfonlayer}{edgelayer}
		\draw [style=x-wire] (21.center) to (4.center);
		\draw [style=y-wire] (39.center) to (42.center);
		\draw [style=a-wire] (40.center) to (43.center);
		\draw [style=x-wire] (46.center) to (47.center);
		\draw [style=y-wire] (45.center) to (5.center);
		\draw [style=a-wire] (40.center) to (49.center);
		\draw [style=y-wire, in=-180, out=90, looseness=1.25] (45.center) to (50.center);
		\draw [style=y-wire, in=90, out=0, looseness=1.25] (50.center) to (42.center);
		\draw [style=y-wire, in=180, out=-90, looseness=1.25] (53.center) to (54.center);
		\draw [style=y-wire, in=-90, out=0, looseness=1.25] (54.center) to (52.center);
		\draw [style=y-wire] (5.center) to (53.center);
		\draw [style=y-wire] (39.center) to (52.center);
	\end{pgfonlayer}
\end{tikzpicture}

%% file: figs/vert.tikz
\[\begin{tikzcd}
	X & Y &&&&& \\
	A & B &&&& X & Y \\
	Z & W &&&& Z & W
	\arrow["P"{inner sep=.8ex}, "\shortmid"{marking}, from=1-1, to=1-2]
	\arrow["{(f_1, \cl H_1)}"', from=1-1, to=2-1]
	\arrow["\ell", between={0.3}{0.7}, Rightarrow, from=1-1, to=2-2]
	\arrow["{(g_1, \cl K_1)}", from=1-2, to=2-2]
	\arrow["Q"{description}, "\shortmid"{marking}, from=2-1, to=2-2]
	\arrow["{(f_2, \cl H_2)}"', from=2-1, to=3-1]
	\arrow["m", between={0.3}{0.7}, Rightarrow, from=2-1, to=3-2]
	\arrow[between={0.2}{0.4}, maps to, from=2-2, to=2-6]
	\arrow["{(g_2, \cl K_2)}", from=2-2, to=3-2]
	\arrow["P"{inner sep=.8ex}, "\shortmid"{marking}, from=2-6, to=2-7]
	\arrow["{(f_2 \circ f_1, \cl H_2 \otimes \cl H_1)}"', from=2-6, to=3-6]
	\arrow["{m\otimes\ell}", between={0.3}{0.7}, Rightarrow, from=2-6, to=3-7]
	\arrow["{(g_2 \circ g_1, \cl K_2 \otimes \cl K_1)}", from=2-7, to=3-7]
	\arrow["R"'{inner sep=.8ex}, "\shortmid"{marking}, from=3-1, to=3-2]
	\arrow["R"'{inner sep=.8ex}, "\shortmid"{marking}, from=3-6, to=3-7]
\end{tikzcd}\]

%% file: figs/vert_id.tikz
\[\begin{tikzcd}
	X & Y \\
	X & Y
	\arrow["P"{inner sep=.8ex}, "\shortmid"{marking}, from=1-1, to=1-2]
	\arrow[equals, nfold, from=1-1, to=2-1]
	\arrow["1", between={0.3}{0.7}, Rightarrow, nfold, from=1-1, to=2-2]
	\arrow[equals, nfold, from=1-2, to=2-2]
	\arrow["P"'{inner sep=.8ex}, "\shortmid"{marking}, from=2-1, to=2-2]
\end{tikzcd}\]

%% file: figs/horiz.tikz
$\begin{tikzcd}
	X & Y & Z &&& X & Z \\
	A & B & C &&& A & C
	\arrow["{P_1}"{inner sep=.8ex}, "\shortmid"{marking}, from=1-1, to=1-2]
	\arrow["{(f, \cl H)}"', from=1-1, to=2-1]
	\arrow["\ell", between={0.3}{0.7}, Rightarrow, from=1-1, to=2-2]
	\arrow["{P_2}"{inner sep=.8ex}, "\shortmid"{marking}, from=1-2, to=1-3]
	\arrow["{(g, \cl K)}"{description}, from=1-2, to=2-2]
	\arrow["m", between={0.3}{0.7}, Rightarrow, from=1-2, to=2-3]
	\arrow[""{name=0, anchor=center, inner sep=0}, "{(h, \cl L)}", from=1-3, to=2-3]
	\arrow["{P_2 \odot P_1}"{inner sep=.8ex}, "\shortmid"{marking}, from=1-6, to=1-7]
	\arrow[""{name=1, anchor=center, inner sep=0}, "{(f, \cl H)}"', from=1-6, to=2-6]
	\arrow["{m\circ\ell}", between={0.3}{0.7}, Rightarrow, from=1-6, to=2-7]
	\arrow["{(h, \cl L)}", from=1-7, to=2-7]
	\arrow["{Q_1}"'{inner sep=.8ex}, "\shortmid"{marking}, from=2-1, to=2-2]
	\arrow["{Q_2}"'{inner sep=.8ex}, "\shortmid"{marking}, from=2-2, to=2-3]
	\arrow["{Q_2 \odot Q_1}"'{inner sep=.8ex}, "\shortmid"{marking}, from=2-6, to=2-7]
	\arrow[between={0.4}{0.6}, maps to, from=0, to=1]
\end{tikzcd}$

%% file: figs/horiz_id.tikz
\[\begin{tikzcd}
	X & X \\
	A & A
	\arrow["\shortmid"{marking}, equals, nfold, from=1-1, to=1-2]
	\arrow["{(f, \cl H)}"', from=1-1, to=2-1]
	\arrow["{\id_{\cl H}}", between={0.3}{0.7}, Rightarrow, nfold, from=1-1, to=2-2]
	\arrow["{(f, \cl H)}", from=1-2, to=2-2]
	\arrow["\shortmid"{marking}, equals, nfold, from=2-1, to=2-2]
\end{tikzcd}\]

%% file: figs/sq1.tikz
$\begin{tikzcd}
	{X} & {Y} \\
	{A} & {B}
	\arrow["{P}"{inner sep=.8ex}, "\shortmid"{marking}, from=1-1, to=1-2]
	\arrow["{({f}, {\mathbb C})}"', from=1-1, to=2-1]
	\arrow["1", between={0.3}{0.7}, Rightarrow, from=1-1, to=2-2]
	\arrow["{({g},{\mathbb C})}", from=1-2, to=2-2]
	\arrow["{Q}"'{inner sep=.8ex}, "\shortmid"{marking}, from=2-1, to=2-2]
\end{tikzcd}$

%% file: figs/window.tikz
\[\begin{tikzcd}
	{X_0} && {X_1} && {X_2} \\
	{A_0} && {A_1} && {A_2} \\
	{Z_0} && {Z_1} && {Z_2} \\
	\\
	{X_0} &&&& {X_2} \\
	\\
	{Z_0} &&&& {Z_2}
	\arrow["{P_1}"{inner sep=.8ex}, "\shortmid"{marking}, from=1-1, to=1-3]
	\arrow["{(f_1, \cl H_1)}"', from=1-1, to=2-1]
	\arrow["{\ell_1}", between={0.3}{0.7}, Rightarrow, from=1-1, to=2-3]
	\arrow["{P_2}"{inner sep=.8ex}, "\shortmid"{marking}, from=1-3, to=1-5]
	\arrow["{(g_1, \cl K_1)}"{description}, from=1-3, to=2-3]
	\arrow["{\ell_2}", between={0.3}{0.7}, Rightarrow, from=1-3, to=2-5]
	\arrow["{(h_1, \cl L_1)}", from=1-5, to=2-5]
	\arrow["{Q_1}"{inner sep=.8ex}, "\shortmid"{marking}, from=2-1, to=2-3]
	\arrow["{(f_2, \cl H_2)}"', from=2-1, to=3-1]
	\arrow["{m_1}", between={0.3}{0.7}, Rightarrow, from=2-1, to=3-3]
	\arrow["{Q_2}"{inner sep=.8ex}, "\shortmid"{marking}, from=2-3, to=2-5]
	\arrow["{(g_2, \cl K_2)}"{description}, from=2-3, to=3-3]
	\arrow["{m_2}", between={0.3}{0.7}, Rightarrow, from=2-3, to=3-5]
	\arrow["{(h_2, \cl L_2)}", from=2-5, to=3-5]
	\arrow["{R_1}"'{inner sep=.8ex}, "\shortmid"{marking}, from=3-1, to=3-3]
	\arrow["{R_2}"'{inner sep=.8ex}, "\shortmid"{marking}, from=3-3, to=3-5]
	\arrow[""{name=0, anchor=center, inner sep=0}, "{P_2 \odot P_1}"{inner sep=.8ex}, "\shortmid"{marking}, from=5-1, to=5-5]
	\arrow["{(f_2 \circ f_1, \cl H_2 \otimes \cl H_1)}"', from=5-1, to=7-1]
	\arrow["{(m_2 \circ m_1) \otimes (\ell_2 \circ \ell_1)}", between={0.3}{0.7}, Rightarrow, from=5-1, to=7-5]
	\arrow["{(h_2 \circ h_1, \cl L_2 \otimes \cl L_1)}", from=5-5, to=7-5]
	\arrow["{R_2 \odot R_1}"'{inner sep=.8ex}, "\shortmid"{marking}, from=7-1, to=7-5]
	\arrow[between={0.2}{0.6}, maps to, from=3-3, to=0]
\end{tikzcd}\]

%% file: figs/two_squares.tikz
\[\begin{tikzcd}
	{X_1} & {Y_1} &&& {X_2} & {Y_2} \\
	{A_1} & {B_1} &&& {A_2} & {B_2}
	\arrow["{P_1}"{inner sep=.8ex}, "\shortmid"{marking}, from=1-1, to=1-2]
	\arrow["{(f_1, \cl H_1)}"', from=1-1, to=2-1]
	\arrow[""{name=0, anchor=center, inner sep=0}, "{\ell_1}", between={0.3}{0.7}, Rightarrow, from=1-1, to=2-2]
	\arrow["{(g_1, \cl K_1)}", from=1-2, to=2-2]
	\arrow["{P_2}"{inner sep=.8ex}, "\shortmid"{marking}, from=1-5, to=1-6]
	\arrow["{(f_2, \cl H_2)}"', from=1-5, to=2-5]
	\arrow[""{name=1, anchor=center, inner sep=0}, "{\ell_2}", between={0.3}{0.7}, Rightarrow, from=1-5, to=2-6]
	\arrow["{(g_2, \cl K_2)}", from=1-6, to=2-6]
	\arrow["{Q_1}"'{inner sep=.8ex}, "\shortmid"{marking}, from=2-1, to=2-2]
	\arrow["{Q_2}"'{inner sep=.8ex}, "\shortmid"{marking}, from=2-5, to=2-6]
	\arrow["\bigotimes"{description}, draw=none, from=1, to=0]
\end{tikzcd}\]

%% file: figs/tensor_squares.tikz
\[\begin{tikzcd}
	{X_1\otimes X_2} && {Y_1 \otimes Y_2} \\
	\\
	{A_1 \otimes A_2} && {B_1 \otimes B_2}
	\arrow["{\sigma_{23}(P_1\otimes P_2)\sigma_{23}}"{inner sep=.8ex}, "\shortmid"{marking}, from=1-1, to=1-3]
	\arrow["{(f_1 \otimes f_2, \cl H_1 \otimes \cl H_2)}"', from=1-1, to=3-1]
	\arrow["{\ell_1 \otimes \ell_2}", between={0.3}{0.7}, Rightarrow, from=1-1, to=3-3]
	\arrow["{(g_1 \otimes g_2, \cl K_1 \otimes \cl K_2)}", from=1-3, to=3-3]
	\arrow["{\sigma_{23}(Q_1\otimes Q_2)\sigma_{23}}"'{inner sep=.8ex}, "\shortmid"{marking}, from=3-1, to=3-3]
\end{tikzcd}\]

%% file: figs/tensor_unit.tikz
\[\begin{tikzcd}
	1 & 1 \\
	1 & 1
	\arrow["\shortmid"{marking}, equals, from=1-1, to=1-2]
	\arrow[equals, from=1-1, to=2-1]
	\arrow["1", between={0.3}{0.7}, Rightarrow, from=1-1, to=2-2]
	\arrow[equals, from=1-2, to=2-2]
	\arrow["\shortmid"{marking}, equals, from=2-1, to=2-2]
\end{tikzcd}\]

%% file: figs/star_unit_qfunc.tikz
\begin{tikzcd}
	{1} & {\op X \otimes X} \\
	{1} & {\op Y \otimes Y}
	\arrow["{\frob {\eta_X}}"{inner sep=.8ex}, "\shortmid"{marking}, from=1-1, to=1-2]
	\arrow[equals, from=1-1, to=2-1]
	\arrow["\eta_{\cl H}", between={0.3}{0.7}, Rightarrow, from=1-1, to=2-2]
	\arrow["{f^\bigstar \otimes f}", from=1-2, to=2-2]
	\arrow["{\frob {\eta_Y}}"'{inner sep=.8ex}, "\shortmid"{marking}, from=2-1, to=2-2]
\end{tikzcd}

%% file: figs/star_counit_qfunc.tikz
\begin{tikzcd}
	{X \otimes \op X} & {1} \\
	{Y \otimes \op Y} & {1}
	\arrow["{\frob {\epsilon_X}}"{inner sep=.8ex}, "\shortmid"{marking}, from=1-1, to=1-2]
	\arrow["{f \otimes f^\bigstar}"', from=1-1, to=2-1]
	\arrow["\epsilon_{\cl H}", between={0.3}{0.7}, Rightarrow, from=1-1, to=2-2]
	\arrow[equals, from=1-2, to=2-2]
	\arrow["{\frob {\epsilon_X}}"'{inner sep=.8ex}, "\shortmid"{marking}, from=2-1, to=2-2]
\end{tikzcd}

%% file: figs/graph_idem.tikz
\begin{tikzpicture}
	\begin{pgfonlayer}{nodelayer}
		\node [style=game] (2) at (1, 0) {$A$};
		\node [style=none] (5) at (-1.75, 1) {};
		\node [style=none] (6) at (-1.75, -1) {};
		\node [style=none] (7) at (1, -1) {};
		\node [style=none] (8) at (1, 1) {};
		\node [style=none] (9) at (0, 0) {$=$};
		\node [style=none] (18) at (-1.75, 0.75) {};
		\node [style=game] (21) at (-1.25, 0) {$A$};
		\node [style=none] (22) at (-1.75, -0.75) {};
		\node [style=game] (23) at (-2.25, 0) {$A$};
	\end{pgfonlayer}
	\begin{pgfonlayer}{edgelayer}
		\draw [style=x-wire] (8.center) to (2);
		\draw [style=x-wire] (2) to (7.center);
		\draw [style=x-wire, in=180, out=-90] (23) to (22.center);
		\draw [style=x-wire] (6.center) to (22.center);
		\draw [style=x-wire, in=180, out=90] (23) to (18.center);
		\draw [style=x-wire] (18.center) to (5.center);
		\draw [style=x-wire, in=0, out=90] (21) to (18.center);
		\draw [style=x-wire, in=0, out=-90] (21) to (22.center);
	\end{pgfonlayer}
\end{tikzpicture}

%% file: figs/graph_self_conj.tikz
\begin{tikzpicture}
	\begin{pgfonlayer}{nodelayer}
		\node [style=none] (31) at (-1, 0.5) {};
		\node [style=none] (33) at (-0.5, -0.5) {};
		\node [style=game] (36) at (0, 0) {$A$};
		\node [style=none] (37) at (1, -0.5) {};
		\node [style=none] (38) at (0.5, 0.5) {};
		\node [style=none] (39) at (1, -1) {};
		\node [style=none] (41) at (-1, 1) {};
		\node [style=none] (43) at (-3, 1) {};
		\node [style=game] (44) at (-3, 0) {$A$};
		\node [style=none] (46) at (-3, -1) {};
		\node [style=none] (47) at (-2, 0) {$=$};
	\end{pgfonlayer}
	\begin{pgfonlayer}{edgelayer}
		\draw [style=x-wire] (39.center) to (37.center);
		\draw [style=x-wire] (37.center)
			 to [in=0, out=90] (38.center)
			 to [in=60, out=-180] (36);
		\draw [style=x-wire] (36)
			 to [in=0, out=-120] (33.center)
			 to [in=-90, out=-180] (31.center)
			 to (41.center);
		\draw [style=x-wire] (46.center) to (44);
		\draw [style=x-wire] (44) to (43.center);
	\end{pgfonlayer}
\end{tikzpicture}

%% file: appendix.tex
\newpage
\appendix
\section{Excluded proofs}
\label{ap:pfs}
We restate Lemma \ref{lem:bimod} here for ease of reading.
\begin{lemma}
Let $\cl H$ be a finite-dimensional Hilbert space that is also an $X$-$Z$ bimodule. $B: \cl H \to \cl H$ be a self-adjoint operator that is also an $X$-$Z$ bimodule map. Then $[B]$ is an $X$-$Z$ bimodule map as well.
\end{lemma}

\begin{proof}
    By definition, $\ran [B] = \ran B$. Note also that $\ker [B] =  (\ran[B])^\perp = (\ran(B))^\perp = \ker B^\dagger = \ker B$.
    Let $h \in \cl H, x \in X, z \in Z$. Decompose $h = b + b^\perp$ where $b \in \ran B = \ran[B]$ and $b^\perp \in \ker B = \ker[B]$.
    
    Write $b = B(s)$ for some $s \in \cl H$. We have
     \begin{align*}
        [B](xbz) &= [B](xB(s)z) \\
        &= [B]B(xsz) \\
        &= B(xsz)\\
        &= xB(s)z\\
        &= x[B](B(s))z\\
        &= xbz
    \end{align*}
    This shows that $\ran B$ is an $X$-$Z$ bimodule.
    
    On the other hand, we have $$B(x b^\perp z) = x B(b^\perp z) = x (0) z = 0$$ so $\ker[B]=\ker B$ is also an $X$-$Z$ bimodule. Putting it all together, we have 
    \begin{align*}
        x [B](h) z &= x [B](b + b^\perp) z\\
        &= x [B](b)z + x[B](b^\perp)z\\
        &= x b z + 0\\
        &= [B] (x b z) + [B](x b^\perp z)\\
        &= [B](xhz)
    \end{align*}
    showing that $[B]$ is an $X$-$Z$ bimodule map.
\end{proof}
